\documentclass[11pt,a4paper]{amsart}

\usepackage{lmodern}
\usepackage{amsmath,amssymb,amsthm,mathtools}
\usepackage{mathrsfs}
\usepackage{enumitem}
\usepackage{microtype}
\usepackage[colorlinks=true,citecolor=blue,linkcolor=blue,urlcolor=blue]{hyperref}

\numberwithin{equation}{section}
\newtheorem{theorem}{Theorem}[section]
\newtheorem{proposition}[theorem]{Proposition}
\newtheorem{lemma}[theorem]{Lemma}

\theoremstyle{definition}
\newtheorem{definition}[theorem]{Definition}
\theoremstyle{remark}
\newtheorem{remark}[theorem]{Remark}

\newcommand{\R}{\mathbb R}

\newcommand{\Ric}{\operatorname{Ric}}
\newcommand{\Rm}{\operatorname{Rm}}
\newcommand{\diver}{\operatorname{div}}
\newcommand{\tr}{\operatorname{tr}}
\newcommand{\II}{\mathrm{II}}

\newcommand{\Vol}{\operatorname{Vol}}
\newcommand{\supp}{\operatorname{supp}}
\newcommand{\Hess}{\operatorname{Hess}}

\title[Critical $p$-Laplace equation with convex boundary]{Critical $p$-Laplace Equation on Complete Manifolds with Convex Boundary}
\author{Jia Li}
\address{School of Mathematical Sciences, Xiamen University, 361005 Xiamen, P. R. China}
\email{lijiamath@stu.xmu.edu.cn}
\subjclass[2020]{35J92, 35B33, 53C21}
\keywords{Critical $p$-Laplace equation, nonnegative Ricci curvature, rigidity theorem}
\date{}

\begin{document}

\begin{abstract}
In this paper, we prove a rigidity theorem for positive finite energy solutions of the critical $p$-Laplace equation, which satisfy the homogeneous Neumann boundary condition for $1<p\leq2$ and $p<n$. Assume that a complete manifold has nonnegative Ricci curvature and smooth convex boundary, the existence of such a solution forces the manifold to be isometric to a Euclidean half space, and the solution is an Aubin--Talenti function centered on its boundary.
\end{abstract}

\maketitle

\section{Introduction}
\quad\quad The classification of positive solutions to the critical $p$-Laplace equation is a central problem in nonlinear analysis. In Euclidean space, the extremal functions of the sharp Sobolev inequality provide the standard profiles for this equation. Aubin \cite{Aubin} and Talenti \cite{Talenti} independently characterized these extremal functions, which, after a suitable normalization, yield the standard family of positive solutions to the critical $p$-Laplace equation. For the case $p=2$, Caffarelli, Gidas and Spruck \cite{CGS} established a complete classification of positive solutions in Euclidean space. Their work was subsequently extended to the nonlinear $p$-Laplace equation by Damascelli, Merch\'an, Montoro and Sciunzi \cite{DMMS}, Sciunzi \cite{Sciunzi}, and V\'etois \cite{Vetois}. In the setting of convex Euclidean cones, Ciraolo, Figalli and Roncoroni \cite{CFR} further established classification results for finite energy solutions of critical anisotropic equations by means of integral identities and optimal transport methods. In particular, their results include the Euclidean half-space with the homogeneous Neumann boundary condition. These works reveal a rigidity phenomenon for critical elliptic equations in Euclidean settings and naturally motivate the study of whether similar classification and rigidity results hold on complete Riemannian manifolds.

On complete Riemannian manifolds without boundary, related rigidity questions have been investigated using integral methods inspired by the Euclidean classification theory. Catino, Monticelli and Roncoroni \cite{CMR} developed a vector field approach and established an integral inequality involving an associated trace-free tensor, which led to geometric rigidity results. Building on this approach, Sun and Wang \cite{SunWang} obtained a sharp nonlinear Kato inequality and derived a corresponding weighted divergence identity, thereby establishing further rigidity and classification results under the assumption of nonnegative Ricci curvature. In particular, these works provide a useful framework for studying finite energy solutions in the boundaryless setting. 

However, there exists additional geometric and analytical difficulties for complete manifolds with boundary. More precisely, the weighted divergence identity acquires an additional boundary contribution involving the second fundamental form. Although the convexity of the boundary provides a favorable sign for this term, its rigorous treatment requires establishing the corresponding integration by parts formula under the weak regularity available for the vector field. Furthermore, a direct doubling argument does not generally resolve this difficulty, since reflecting the metric across the boundary need not produce a smooth Riemannian metric without additional compatibility conditions near the boundary. These observations indicate that extending the existing rigidity theory to manifolds with convex boundary requires a boundary-adapted formulation of the weighted divergence identity.

Motivated by these considerations, we study the critical $p$-Laplace equation with homogeneous Neumann boundary condition on complete Riemannian manifolds with nonnegative Ricci curvature and smooth convex boundary. Our aim is to determine whether the existence of a positive finite energy solution forces rigidity of the ambient geometry.

For $n\geq2$ and $1<p\leq2$ with $p<n$, let $p^*=np/(n-p)$ and write
\[
\Delta_pu=\operatorname{div}(|\nabla u|^{p-2}\nabla u).
\]
We consider the equation
\begin{equation}\label{eq:intro-equation}
 -\Delta_pu=u^{p^*-1}
 \quad\text{in }M
\end{equation}
with its natural homogeneous Neumann boundary condition. At $p=2$ one has $n\geq3$, and \eqref{eq:intro-equation} becomes $-\Delta u=u^{(n+2)/(n-2)}$ with $\partial_\nu u=0$. We can now state the main result.

\begin{theorem}\label{thm:main}
Let $n\geq2$ and $1<p\leq2$ with $p<n$. Let $(M^n,g)$ be a connected, complete noncompact Riemannian manifold with nonnegative Ricci curvature and convex boundary.
If there exists a positive weak solution
$
 u\in W^{1,p}_{\mathrm{loc}}(M)
 \cap L^\infty_{\mathrm{loc}}(M)
$
of \eqref{eq:intro-equation} with homogeneous Neumann boundary condition in the sense of Definition~\ref{def:weak-solution}, satisfying
\[
 \int_M (|\nabla u|^p+u^{p^*})\,dV_g<\infty,
\]
then $(M,g)$ is isometric to the Euclidean closed half-space
$\overline{\R^n_+}$.
Moreover, let
\[
 \Phi:(M,g)\longrightarrow
 \overline{\R^n_+}
\]
be an isometry and set
$\widetilde u=u\circ\Phi^{-1}$.
Then there exist constants $A,B>0$ and a point
$x_0\in\partial\R^n_+$ such that
\begin{equation}\label{eq:main-bubble}
 \widetilde u(x)
 =
 \bigl(A+B|x-x_0|^{\frac p{p-1}}\bigr)^{-\frac{n-p}{p}},
\end{equation}
where
\begin{equation}\label{eq:constant-relation}
 nAB^{p-1}
 =
 \left(\frac{p-1}{n-p}\right)^{p-1}.
\end{equation}
In particular, when $p=2$ the profile is $\widetilde u(x)=(A+B|x-x_0|^2)^{-(n-2)/2}$ with $n(n-2)AB=1$.
\end{theorem}

We now place our result in the context of several related developments concerning critical elliptic equations and nonlinear boundary value problems. In Euclidean space, further classification and stability results for the critical $p$-Laplace equation were obtained by V\'etois \cite{Vetois2024}, Ou \cite{Ou}, and Ciraolo and Gatti \cite{CiraoloGattiClass,CiraoloGattiStab}. For quasilinear elliptic equations with Neumann or Robin boundary conditions in convex Euclidean domains, Ciraolo, Corso and Roncoroni \cite{CCR} established classification and nonexistence results by means of integral identities. Other related boundary value problems have also been studied by Madeira, Miyagaki and N\'obrega \cite{MadeiraMiyagakiNobrega} and Yu and Zhou \cite{YuZhou}. These works provide important results for critical elliptic equations in Euclidean settings, where the ambient geometry is prescribed. In contrast, under the curvature and boundary convexity assumptions of Theorem~\ref{thm:main}, our result addresses a geometric rigidity question: the existence of a positive finite energy solution forces the underlying complete Riemannian manifold to be isometric to the Euclidean half-space.

The proof of Theorem~\ref{thm:main} is based on a boundary-adapted weighted divergence identity and several analytic and geometric estimates. A first step is to establish sufficient local regularity of the nonlinear stress field
\[
 S=|\nabla u|^{p-2}\nabla u
\]
up to the boundary. Second-order regularity and boundary estimates for nonlinear $p$-Laplace type equations have been studied by Cianchi and Maz'ya \cite{CianchiMazya}, Montoro, Muglia and Sciunzi \cite{MMS}, and Antonini, Ciraolo and Pagliarin \cite{ACP}. In our setting, we obtain the required local $W^{1,2}$ regularity through a regularization argument combined with an intrinsic integral estimate that incorporates both the ambient Ricci curvature and the second fundamental form of the boundary. This regularity enables us to establish a weak Green formula for tangent vector fields and derive the corresponding boundary version of the weighted divergence identity. The convexity of the boundary ensures that the resulting boundary contribution has the required sign. Combining this identity with a sharp algebraic inequality for the trace-free part of the derivative of the transformed vector field, we obtain an integral inequality that leads to the desired rigidity.

A further key step is to show that the cutoff error at infinity vanishes under the finite energy assumption. This is achieved by combining volume comparison with a lower bound for positive $p$-supersolutions. The volume comparison relies on the characterization of complete Riemannian manifolds with nonnegative Ricci curvature and convex boundary as $\mathrm{RCD}(0,n)$ spaces, established by Honda and Sun \cite{HondaSun}, together with the distance Laplacian comparison on $\mathrm{RCD}$ spaces \cite{GigliViolo}. Once the cutoff error vanishes, the equality case yields a homothetic vector field tangent to the boundary. An analysis of its global flow then establishes the Euclidean half-space rigidity, and the explicit form of the solution follows from the resulting vector field equation.

The paper is organized as follows. Section~2 introduces the necessary preliminaries and the weak formulation of the Neumann problem, and establishes the local regularity of the stress field together with the distance comparison estimate. In Section~3, we derive the weighted divergence identity and establish the associated algebraic inequality. Section~4 is devoted to the analysis of the cutoff error and the resulting equality case, which leads to the global geometric rigidity and completes the proof of Theorem~\ref{thm:main}.

\section{Preliminaries and regularity}

\quad\quad Throughout the paper, we always assume that $M$ is a connected complete Riemannian manifold with nonempty smooth boundary. All distances and metric balls are taken with respect to the intrinsic length distance. The outward unit normal vector field of $\partial M$ in $M$ is denoted by $\nu$, and the second fundamental form of $\partial M$ is defined by
\begin{equation*}
 \II(X,Y)=\langle\nabla_X\nu,Y\rangle,
 \qquad X,Y\in T\partial M.
\end{equation*}
Thus $\II\geq0$ means that the boundary is convex. We adopt the curvature convention
\begin{align*}
 R(X,Y)Z&=\nabla_X\nabla_YZ-\nabla_Y\nabla_XZ-\nabla_{[X,Y]}Z,\\
 \Ric(X,Y)&=\sum_{i=1}^n\langle R(e_i,X)Y,e_i\rangle.
\end{align*}
In particular, the commutation identity \eqref{eq:vector-divergence} holds. As usual, $dV_g$ and $dA_g$ denote the Riemannian volume and boundary measures. Throughout, $1<p\leq2$ and $p<n$. The critical Sobolev exponent is $p^*=np/(n-p)$, and
\begin{equation*}
 \Delta_pu=\diver(|\nabla u|^{p-2}\nabla u).
\end{equation*}

Here and below the map $\xi\mapsto|\xi|^{q-2}\xi$, $q>1$, is extended continuously at $\xi=0$ and is the identity when $q=2$.

\begin{definition}\label{def:weak-solution}
A positive weak solution of \eqref{eq:intro-equation} with homogeneous Neumann boundary condition is a function
\begin{equation*}
 u\in W^{1,p}_{\mathrm{loc}}(M)\cap L^\infty_{\mathrm{loc}}(M),
 \qquad u>0\quad\text{almost everywhere},
\end{equation*}
such that
\begin{equation}\label{eq:weak-formulation}
 \int_M\langle|\nabla u|^{p-2}\nabla u,\nabla\varphi\rangle\,dV_g
 =\int_Mu^{p^*-1}\varphi\,dV_g
\end{equation}
for every $\varphi\in C_c^\infty(\overline M)$. In particular, test functions need not vanish on $\partial M$. We say that $u$ has finite energy if
\begin{equation*}
 \int_M(|\nabla u|^p+u^{p^*})\,dV_g<\infty.
\end{equation*}
\end{definition}

We first obtain the local regularity which will be used in the integral argument. For the weak solutions defined above, the right hand side $u^{p^*-1}$ is locally bounded. The standard boundary regularity theory for quasilinear equations gives $u\in C^{1,\alpha}_{\mathrm{loc}}(\overline M)$ for some $\alpha\in(0,1)$. 
 In boundary coordinates, this equation is a quasilinear divergence form equation with smooth coefficients, and the homogeneous Neumann condition is its natural conormal boundary condition. 
The standard boundary regularity theory therefore applies; see Lieberman \cite{Lieberman,LiebermanOblique,LiebermanHigher}. The strong maximum principle and the boundary point lemma, together with the homogeneous Neumann condition, imply that the continuous representative is strictly positive on $\overline M$. In particular, $f=u^{p^*-1}$ is locally H\"older continuous.  We next prove the stronger Sobolev regularity of the stress field.

\begin{proposition}\label{prop:stress-regularity}
Let $1<p\leq2$ with $p<n$. Suppose that $u\in C^{1,\alpha}_{\mathrm{loc}}(\overline M)$ is a weak solution of
\[
 -\Delta_pu=f
\]
with homogeneous Neumann boundary condition, where $f\in C^{0,\alpha}_{\mathrm{loc}}(\overline M)$. If $\Ric\geq0$ and $\II\geq0$, then
\[
 |\nabla u|^{p-2}\nabla u\in W^{1,2}_{\mathrm{loc}}(\overline M;TM).
\]
\end{proposition}

\begin{proof}
When $p=2$, the equation is $-\Delta u=f$ with $\partial_\nu u=0$. Local $W^{2,2}$ regularity for the Poisson equation, up to the smooth Neumann boundary, gives $S=\nabla u\in W^{1,2}_{\mathrm{loc}}(\overline M;TM)$. The following regularization argument also covers the endpoint, at which the regularized functional coincides with the original one.

Fix a point of $\overline M$. The interior case is treated by the same argument without a boundary contribution. Near a boundary point, we can choose a relatively compact coordinate neighbourhood $\Omega$ with a smooth portion $\Gamma_N\subset\partial M$ and an interior boundary $\Gamma_D$. All cut-off functions used below vanish on a neighbourhood of $\Gamma_D$, while they may be nonzero on $\Gamma_N$. This distinction removes any boundary term associated with the prescribed trace on the artificial boundary.

Write $f_0=f|_\Omega$. The function $u$ is the unique minimizer, among $v\in W^{1,p}(\Omega)$ with the trace of $u$ on $\Gamma_D$, of
\[
 \mathcal E_0(v)=\frac1p\int_\Omega|\nabla v|^p\,dV_g-\int_\Omega f_0v\,dV_g.
\]
Indeed, the weak Neumann formulation makes its first variation vanish for every variation with zero trace on $\Gamma_D$, and strict convexity gives uniqueness. For $0<\varepsilon<1$, let $u_\varepsilon$ minimize
\begin{equation}\label{eq:regularized-functional}
 \mathcal E_\varepsilon(v)=\frac1p\int_\Omega
 \bigl((\varepsilon^2+|\nabla v|^2)^{p/2}-\varepsilon^p\bigr)\,dV_g
 -\int_\Omega f_0v\,dV_g.
\end{equation}
Since $0<p/2\leq1$, subadditivity and monotonicity give
\begin{equation}\label{eq:regularized-growth}
 t^p-\varepsilon^p\leq(\varepsilon^2+t^2)^{p/2}-\varepsilon^p\leq t^p,
 \qquad t\geq0.
\end{equation}
The direct method, the Poincar\'e inequality for functions with zero trace on $\Gamma_D$, and the boundedness of $f_0$ give a uniform $W^{1,p}(\Omega)$ bound. The regularized functionals satisfy the uniform estimate
\[
 |\mathcal E_\varepsilon(v)-\mathcal E_0(v)|
 \leq\frac{\varepsilon^p}{p}\Vol(\Omega)
\]
for every admissible $v$. The minimality of $u_\varepsilon$ and $u$ implies that
\[
 \mathcal E_0(u)\leq\mathcal E_0(u_\varepsilon)
 \leq\mathcal E_0(u)+\frac{2\varepsilon^p}{p}\Vol(\Omega).
\]
Therefore, every weak limit of $u_\varepsilon$ minimizes $\mathcal E_0$ and equals $u$. By compactness of $W^{1,p}(\Omega)\hookrightarrow L^p(\Omega)$, the linear terms converge. Consequently,
\[
 \int_\Omega|\nabla u_\varepsilon|^p\,dV_g
 \longrightarrow\int_\Omega|\nabla u|^p\,dV_g.
\]
Weak convergence together with convergence of these norms and uniform convexity of $L^p$ yields
\begin{equation}\label{eq:strong-convergence-regularization}
 u_\varepsilon\longrightarrow u\quad\text{strongly in }W^{1,p}(\Omega).
\end{equation}

Set
\[
 S_\varepsilon=(\varepsilon^2+|\nabla u_\varepsilon|^2)^{\frac{p-2}{2}}
 \nabla u_\varepsilon,\qquad A_\varepsilon(Y)=\nabla_YS_\varepsilon.
\]
The Euler equation of \eqref{eq:regularized-functional} is
\[
 \diver S_\varepsilon=-f_0\quad\text{in }\Omega,\qquad
 \langle S_\varepsilon,\nu\rangle=0\quad\text{on }\Gamma_N.
\]
We justify the differential identities on sets whose closure does not meet $\Gamma_D$. Fix $\varepsilon>0$ and a smaller boundary neighbourhood $U$ with $\overline U\cap\Gamma_D=\varnothing$. In Fermi coordinates, the operator is a divergence form quasilinear equation with smooth spatial coefficients and conormal data on the flat boundary portion. The regularized equation has the standard $p$ growth and strict monotonicity. Since $f_0$ and the prescribed trace of $u$ are bounded, local boundary boundedness estimates for conormal problems first yield $u_\varepsilon\in L^\infty_{\mathrm{loc}}(U\cup\Gamma_N)$. The local boundary gradient estimates and $C^{1,\theta}$ regularity for quasilinear conormal problems have been established by Lieberman \cite{LiebermanOblique,LiebermanHigher}, then we have $\|\nabla u_\varepsilon\|_{L^\infty(U')}<\infty$ for fixed $\varepsilon$ and every smaller boundary neighbourhood $U'\Subset U\cup\Gamma_N$. If $a_\varepsilon(x,\xi)=(\varepsilon^2+|\xi|_g^2)^{(p-2)/2}\xi$, its derivative in $\xi$ has eigenvalues between
\[
 (p-1)(\varepsilon^2+|\xi|_g^2)^{(p-2)/2}
 \quad\text{and}\quad
 (\varepsilon^2+|\xi|_g^2)^{(p-2)/2}.
\]
On this bounded gradient range the operator is uniformly elliptic; its lower ellipticity constant may depend on $\varepsilon$. The conormal boundary condition is $\partial_\nu u_\varepsilon=0$ because the scalar coefficient multiplying $\nabla u_\varepsilon$ is positive. On $U'$, the linearized equation is uniformly elliptic with a uniformly oblique boundary operator, with constants allowed to depend on $\varepsilon$. Since $f_0$ is locally H\"older continuous and the metric and boundary are smooth, the local boundary regularity theory for such quasilinear equations (see Lieberman \cite{LiebermanOblique,LiebermanHigher} and the boundary Schauder theory in Gilbarg and Trudinger \cite{GT}) yields the second derivatives needed for the calculations below. Equivalently, one may first approximate the source by smooth functions and apply the identities to the resulting smooth solutions, before passing to the source limit. The estimates below involve only $\|f_0\|_{L^2}$, $\|S_\varepsilon\|_{L^2}$ and the cut-off function, so their constants are independent of the source approximation. 

Let
\[
 e_\varepsilon=\frac{\nabla u_\varepsilon}
 {\sqrt{\varepsilon^2+|\nabla u_\varepsilon|^2}},\qquad
 L_\varepsilon=I+(p-2)e_\varepsilon\otimes e_\varepsilon.
\]
The eigenvalues of $L_\varepsilon$ lie in $[p-1,1]$. Moreover,
\[
 A_\varepsilon=(\varepsilon^2+|\nabla u_\varepsilon|^2)^{\frac{p-2}{2}}
 L_\varepsilon\Hess u_\varepsilon.
\]
If $L$ is symmetric with $(p-1)I\leq L\leq I$ and $B$ is symmetric, then $LB$ is similar to the symmetric matrix $L^{1/2}BL^{1/2}$. Hence
\[
 \tr((LB)^2)=|L^{1/2}BL^{1/2}|^2\geq(p-1)|LB|^2,
\]
and consequently
\begin{equation}\label{eq:Aepsilon-estimate}
 \tr(A_\varepsilon^2)\geq(p-1)|A_\varepsilon|^2.
\end{equation}

For a smooth vector field $X$, write $G_X=\diver X$. The Ricci commutation formula gives
\begin{equation}\label{eq:vector-divergence}
 \diver(G_XX-\nabla_XX)
 =G_X^2-\tr((\nabla X)^2)-\Ric(X,X).
\end{equation}
For vector field $X$ which is tangent to $\partial M$, the differentiation of $\langle X,\nu\rangle=0$ along $X$ yields
\begin{equation}\label{eq:vector-boundary-flux}
 \langle G_XX-\nabla_XX,\nu\rangle=\II(X,X).
\end{equation}
Choose $\eta\in C_c^\infty(\Omega\cup\Gamma_N)$ with $\supp\eta\cap\Gamma_D=\varnothing$. Applying \eqref{eq:vector-divergence}--\eqref{eq:vector-boundary-flux} to $X=S_\varepsilon$ and integrating by parts, we have
\begin{align}
 &\int_\Omega\eta^2\tr(A_\varepsilon^2)\,dV_g
 +\int_\Omega\eta^2\Ric(S_\varepsilon,S_\varepsilon)\,dV_g
 +\int_{\Gamma_N}\eta^2\II(S_\varepsilon,S_\varepsilon)\,dA_g\notag\\
 &\qquad=\int_\Omega\eta^2f_0^2\,dV_g
 +2\int_\Omega\eta\langle-f_0S_\varepsilon
 -\nabla_{S_\varepsilon}S_\varepsilon,\nabla\eta\rangle\,dV_g.
 \label{eq:stress-integral}
\end{align}
We note that the choice of support function  removes every interior boundary contribution. Since
\[
 |f_0|=|\diver S_\varepsilon|\leq\sqrt n\,|A_\varepsilon|,
 \qquad |\nabla_{S_\varepsilon}S_\varepsilon|
 \leq|A_\varepsilon|\,|S_\varepsilon|,
\]
Using Young's inequality, \eqref{eq:Aepsilon-estimate}, $\Ric\geq0$ and $\II\geq0$, we obtain
\begin{equation}\label{eq:uniform-stress-estimate}
 \int_\Omega\eta^2|\nabla S_\varepsilon|^2\,dV_g
 \leq C(n,p)\left(\int_\Omega\eta^2f_0^2\,dV_g
 +\int_\Omega|S_\varepsilon|^2|\nabla\eta|^2\,dV_g\right).
\end{equation}
For $1<p\leq2$,
\[
 |S_\varepsilon|\leq|\nabla u_\varepsilon|^{p-1},
 \qquad 2(p-1)\leq p.
\]
The uniform $W^{1,p}$ bound therefore yields a uniform $L^2(\Omega)$ bound for $S_\varepsilon$. By \eqref{eq:uniform-stress-estimate}, it follows that $S_\varepsilon$ is bounded in $W^{1,2}$ on each smaller neighbourhood meeting $\Gamma_N$.

Finally, $\xi\mapsto|\xi|^{p-2}\xi$ is H\"older continuous of order $p-1$. Thus \eqref{eq:strong-convergence-regularization} implies
\[
 |\nabla u_\varepsilon|^{p-2}\nabla u_\varepsilon
 \longrightarrow |\nabla u|^{p-2}\nabla u
 \quad\text{strongly in }L^{p'}(\Omega),\qquad p'=\frac p{p-1}\geq2.
\]
The elementary bound
\[
 \left|(\varepsilon^2+|\xi|^2)^{\frac{p-2}{2}}\xi
 -|\xi|^{p-2}\xi\right|\leq C_p\varepsilon^{p-1}
\]
shows that $S_\varepsilon$ converges to $|\nabla u|^{p-2}\nabla u$ strongly in $L^2(\Omega)$. The local $W^{1,2}$ bounds and weak compactness complete the proof.
\end{proof}

The natural Neumann formulation also identifies the boundary trace of the stress field. We state this explicitly because the tangency assumption is essential for the subsequent Green formula.

\begin{lemma}\label{lem:stress-tangency}
Under the assumptions of Proposition~\ref{prop:stress-regularity}, let $S=|\nabla u|^{p-2}\nabla u$. Then the Sobolev trace of $S$ satisfies
\begin{equation*}
 \langle S,\nu\rangle=0\quad\text{in }H^{1/2}_{\mathrm{loc}}(\partial M).
\end{equation*}
Consequently, if $u$ is strictly positive on $\overline M$, the field $Z=u^{-a}S$, with $a$ defined in \eqref{eq:exponents}, belongs to $W^{1,2}_{\mathrm{loc}}(\overline M;TM)$ and is tangent to $\partial M$ in the trace sense.
\end{lemma}

\begin{proof}
By Proposition~\ref{prop:stress-regularity}, $S\in W^{1,2}_{\mathrm{loc}}(\overline M;TM)$, so the trace of $\langle S,\nu\rangle$ is well defined in $H^{1/2}_{\mathrm{loc}}(\partial M)$. The equation $\diver S=-f$ holds in distributions, with $f\in L^2_{\mathrm{loc}}$. For any $\varphi\in C_c^\infty(\overline M)$, we have
\begin{align*}
 \int_{\partial M}\varphi\langle S,\nu\rangle\,dA_g
 &=\int_M\langle S,\nabla\varphi\rangle\,dV_g
   +\int_M\varphi\,\diver S\,dV_g\\
 &=\int_M f\varphi\,dV_g-\int_M f\varphi\,dV_g=0.
\end{align*}
 The density of smooth boundary traces proves $\langle S,\nu\rangle=0$ in $H^{1/2}_{\mathrm{loc}}(\partial M)$. Since $u^{-a}$ is locally bounded and has a locally bounded first derivative, multiplication by $u^{-a}$ preserves local $W^{1,2}$ regularity and the zero normal trace. Hence $Z$ is tangent to the boundary.
\end{proof}

The next lemma gives the lower bound needed when the weight in the finite energy estimate has a negative exponent. We use the intrinsic distance on $M$.

\begin{lemma}\label{lem:lower-bound}
Assume that $M$ has nonnegative Ricci curvature and convex boundary. Let $u\in C(\overline M)$ be strictly positive and a weak $p$-supersolution on $M$, in the sense that
\[
 \int_M\langle|\nabla u|^{p-2}\nabla u,\nabla\varphi\rangle\,dV_g\geq0
\]
for every nonnegative compactly supported test function $\varphi\in W^{1,p}(M)$. Then, for every fixed $o\in M$, there exists $C>0$ such that
\begin{equation}\label{eq:lower-bound}
 u(x)\geq C(1+d_g(o,x))^{-\frac{n-p}{p-1}}
\end{equation}
for all $x\in\overline M$.
\end{lemma}

\begin{proof}
By the characterization of smooth manifolds with convex boundary as RCD spaces, due to Honda and Sun \cite[Theorem 4.4]{HondaSun}, the metric measure space $(M,d_g,dV_g)$ is an $\mathrm{RCD}(0,n)$ space. We use the squared distance comparison $\Delta(r^2)\leq2n$ in the measure valued sense and $|\nabla r|=1$ almost everywhere; see Gigli and Violo \cite[(2.9)--(2.10)]{GigliViolo}. For $r(x)=d_g(o,x)$, we have
\begin{equation}\label{eq:laplacian-comparison}
 \Delta r\leq\frac{n-1}{r}
\end{equation}
on $M\setminus\{o\}$ in the measure valued sense. More explicitly, the distance comparison for $\mathrm{RCD}(0,n)$ spaces (see \cite{Gigli} and  \cite{GigliMondinoSemola}) means that
\begin{equation}\label{eq:laplacian-comparison-weak}
 -\int_M\langle\nabla r,\nabla\psi\rangle\,dV_g
 \leq (n-1)\int_M\frac{\psi}{r}\,dV_g,
 \qquad 0\leq\psi\in\operatorname{Lip}_c(M\setminus\{o\}).
\end{equation}
This distributional interpretation follows the definition of Gigli, Mondino and Semola \cite[Definition~3.1]{GigliMondinoSemola}. The Laplacian arises from the Cheeger energy on $W^{1,2}(M)$, with no imposed zero boundary trace; consequently \eqref{eq:laplacian-comparison-weak} permits test functions nonzero on the physical boundary. The measure valued comparison includes the singular part supported on the cut locus. The Bishop--Gromov comparison for the same RCD space yields
\begin{equation}\label{eq:volume-growth}
 \Vol(B_R(o))\leq\omega_nR^n.
\end{equation}

Set
\[
 q=\frac{n-p}{p-1}>0,\qquad w=r^{-q}.
\]
Since $|\nabla r|=1$ almost everywhere and $(q+1)(p-1)=n-1$, we have
\[
 |\nabla w|^{p-2}\nabla w
 =-q^{p-1}r^{-(n-1)}\nabla r.
\]
Let $\varphi\geq0$ be a Lipschitz function that is supported away from $o$. Using $\psi=r^{-(n-1)}\varphi$ in \eqref{eq:laplacian-comparison-weak}, we have
\begin{align*}
 -\int_M r^{-(n-1)}\langle\nabla r,\nabla\varphi\rangle\,dV_g
 +(n-1)\int_Mr^{-n}\varphi\,dV_g
 \leq(n-1)\int_Mr^{-n}\varphi\,dV_g.
\end{align*}
It follows that
\[
 \int_Mr^{-(n-1)}\langle\nabla r,\nabla\varphi\rangle\,dV_g\geq0,
\]
and hence
\begin{equation}\label{eq:w-subsolution}
 \int_M\langle|\nabla w|^{p-2}\nabla w,\nabla\varphi\rangle\,dV_g\leq0.
\end{equation}
Thus $\Delta_p w\geq0$ in the weak sense, or equivalently $w$ is a weak subsolution of $-\Delta_p w=0$ on $M\setminus\{o\}$, with the boundary understood in the natural Neumann sense.

Choose $r_0>0$ and $A>0$ so small that
\[
 Ar_0^{-q}<\min_{\overline{B_{r_0}(o)}}u.
\]
For $R>r_0$, put
\[
 w_R=A(r^{-q}-R^{-q})\quad\text{on }B_R(o)\setminus\overline{B_{r_0}(o)}.
\]
The function $w_R$ is also a weak $p$-subsolution. It is strictly below $u$ near the two interior boundary levels $r=r_0$ and $r=R$. Since $r\geq r_0$ on the annulus, $w_R$ and its gradient are bounded. 
Thus $(w_R-u)_+$ is admissible; it vanishes near the interior boundaries but need not vanish on $\partial M$. Testing the subsolution inequality for $w_R$ and the supersolution inequality for $u$ with $\zeta=(w_R-u)_+$ and subtracting, we obtain
\[
 \int_M\left\langle |\nabla w_R|^{p-2}\nabla w_R-|\nabla u|^{p-2}\nabla u,\nabla\zeta\right\rangle dV_g\leq0.
\]
On the set where $\zeta>0$, one has $\nabla\zeta=\nabla w_R-\nabla u$. The strict monotonicity of $\xi\mapsto|\xi|^{p-2}\xi$ therefore implies $\nabla\zeta=0$ almost everywhere. Since $\zeta$ has compact support, it follows that $\zeta=0$, and hence
\[
 w_R\leq u
 \quad\text{on }B_R(o)\setminus\overline{B_{r_0}(o)}.
\]
Let $R\to\infty$ and we obtain $u\geq Ar^{-q}$ outside $B_{r_0}(o)$. Positivity and continuity on the compact set $\overline{B_{r_0}(o)}$ complete the proof.
\end{proof}

\section{An integral identity}

We now establish the integral identity that contains the boundary curvature term. The formulation below is designed for vector fields with only one weak derivative; in particular, it does not require a classical boundary trace of their covariant derivatives.

\begin{lemma}\label{lem:weak-green}
Let $X\in W^{1,2}_{\mathrm{loc}}(\overline M;TM)$ be tangent to $\partial M$ in the trace sense. Set
\[
 G_X=\diver X,\qquad F_X=G_XX-\nabla_XX.
\]
For every $\psi\in C_c^\infty(\overline M)$, we have
\begin{align}
 &\int_M\psi\left[G_X^2-\tr((\nabla X)^2)-\Ric(X,X)\right]dV_g
 +\int_M\langle F_X,\nabla\psi\rangle\,dV_g\notag\\
 &\qquad=\int_{\partial M}\psi\,\II(X,X)\,dA_g.
 \label{eq:weak-green}
\end{align}
\end{lemma}

\begin{proof}
For smooth vector field $X$, the Ricci commutation formula gives \eqref{eq:vector-divergence}, while tangency gives \eqref{eq:vector-boundary-flux}. The divergence theorem applied to $\psi F_X$ yields \eqref{eq:weak-green}.

We pass to the Sobolev case by approximation. In a boundary Fermi coordinate neighbourhood, decompose $X$ into its tangential and normal components. The normal component has zero trace. Extend the tangential components evenly and the normal component oddly across the boundary, and then mollify with a kernel symmetric with respect to the boundary hyperplane. After reconstructing the vector field and using a partition of unity, we obtain smooth vector fields $X_j$ tangent to the boundary such that
\[
 X_j\longrightarrow X\quad\text{strongly in }W^{1,2}_{\mathrm{loc}}.
\]
The terms $G_{X_j}^2$ and $\tr((\nabla X_j)^2)$ converge in $L^1_{\mathrm{loc}}$. Also, $F_{X_j}\to F_X$ in $L^1_{\mathrm{loc}}$, by H\"older's inequality. The trace theorem gives
\[
 X_j|_{\partial M}\longrightarrow X|_{\partial M}
 \quad\text{strongly in }L^2_{\mathrm{loc}}(\partial M).
\]
Since $\II$ is bounded on compact boundary pieces, the boundary integrals converge in $L^1$. Passing to the limit, we can obtain \eqref{eq:weak-green}.
\end{proof}

We next introduce the vector field adapted to the critical equation. Define
\begin{equation}\label{eq:exponents}
 a:=\frac{n(p-1)}{n-p},\qquad
 b:=\frac{p(n-1)}{n-p},\qquad
 c:=\frac p{n-p}.
\end{equation}
These exponents satisfy
\begin{equation}\label{eq:exponent-relations}
 b=a+1,\qquad b=(n-1)c,
 \qquad \frac{n-1}{n}a=\frac{p-1}{p}b.
\end{equation}
Let
\begin{equation}\label{eq:stress-Z}
 S:=|\nabla u|^{p-2}\nabla u,
 \qquad Z:=u^{-a}S,
 \qquad V(Y):=\nabla_YZ,
 \qquad G:=\diver Z.
\end{equation}
By Proposition~\ref{prop:stress-regularity} and Lemma~\ref{lem:stress-tangency}, $S$ and $Z$ belong to $W^{1,2}_{\mathrm{loc}}(\overline M)$ and have zero normal trace on $\partial M$. Since $u\in C^{1,\alpha}_{\mathrm{loc}}(\overline{M})$ and is positive, both $S$ and $Z$ are locally bounded. Moreover,
\[
 \nabla u=|S|^{p'-2}S,\qquad p'=\frac p{p-1}\geq2,
\]
where the inverse stress map is locally Lipschitz for $p'\geq2$ and is the identity at $p'=2$. The Sobolev chain rule gives $\nabla u\in W^{1,2}_{\mathrm{loc}}(\overline{M})$ and hence $u\in W^{2,2}_{\mathrm{loc}}(\overline{M})$.

\begin{lemma}\label{lem:critical-divergence}
In the weak sense,
\begin{equation}\label{eq:G-formula}
 G=-u^c-au^{-b}|\nabla u|^p.
\end{equation}
Moreover, $G\in W^{1,2}_{\mathrm{loc}}(\overline M)$.
\end{lemma}

\begin{proof}
The product rule and the equation give
\begin{align*}
 G
 &=\diver(u^{-a}S)\\
 &=u^{-a}\diver S-au^{-a-1}\langle\nabla u,S\rangle\\
 &=-u^{-a}u^{p^*-1}-au^{-a-1}|\nabla u|^p.
\end{align*}
The exponent identities
\[
 p^*-1-a=c,\qquad a+1=b
\]
give \eqref{eq:G-formula}. Since $S\in W^{1,2}_{\mathrm{loc}}$ and is locally bounded, and since
\[
 |\nabla u|^p=|S|^{p'},\qquad p'=\frac p{p-1}\geq2,
\]
the Sobolev chain rule gives $|\nabla u|^p\in W^{1,2}_{\mathrm{loc}}$. Formula \eqref{eq:G-formula} then implies $G\in W^{1,2}_{\mathrm{loc}}$.
\end{proof}

The next algebraic estimate is the source of the nonnegative term in the integral identity.

\begin{lemma}\label{lem:algebra}
At almost every point of $M$,
\begin{equation}\label{eq:Q-estimate}
 Q(V):=\tr(V^2)-\frac{G^2}{n}
 \geq\frac{2(p-1)}{1+(p-1)^2}\left|V-\frac GnI\right|^2.
\end{equation}
\end{lemma}

\begin{proof}
We first show that the critical set $\mathcal C=\{\nabla u=0\}$ has measure zero. Since $S\in W^{1,2}_{\mathrm{loc}}$, the locality property of Sobolev gradients gives $\nabla S=0$ almost everywhere on $\{S=0\}=\mathcal C$. Thus $\nabla Z=0$ and $G=0$ almost everywhere on $\mathcal C$. On the other hand, \eqref{eq:G-formula} gives $G=-u^c<0$ almost everywhere on $\mathcal C$. Hence $\Vol(\mathcal C)=0$.

We may therefore work where $\nabla u\ne0$. Put
\[
 e=\frac{\nabla u}{|\nabla u|},\qquad
 L=I+(p-2)e\otimes e,
\]
and define the symmetric endomorphism
\[
 B=\operatorname{Hess}u-\frac{a}{(p-1)u}\nabla u\otimes\nabla u.
\]
A direct differentiation of $Z=u^{-a}|\nabla u|^{p-2}\nabla u$ gives
\begin{equation}\label{eq:V-factorization}
 V=u^{-a}|\nabla u|^{p-2}LB.
\end{equation}
The eigenvalues of $L$ are $p-1$ in the direction $e$ and $1$ on its orthogonal complement. In particular,
\[
 (p-1)I\leq L\leq I.
\]
Set
\[
 W=u^{-a}|\nabla u|^{p-2}L^{1/2}BL^{1/2}.
\]
Then $W$ is symmetric and
\[
 V=L^{1/2}WL^{-1/2}.
\]
Consequently,
\[
 \tr(V)=\tr(W)=G,\qquad
 \tr(V^2)=\tr(W^2)=|W|^2.
\]
It follows that
\[
 Q(V)=|W|^2-\frac{(\tr W)^2}{n}=|W^\circ|^2,
\]
where $W^\circ=W-\frac{\tr W}{n}I$. Since scalar multiples of the identity are preserved by conjugation,
\[
 V^\circ:=V-\frac GnI=L^{1/2}W^\circ L^{-1/2}.
\]
Under the substitution $w=u^{-p/(n-p)}$ we have
\begin{equation*}
 |\nabla w|^{p-2}\nabla w
 =-\left(\frac p{n-p}\right)^{p-1} Z;
\end{equation*}
thus the corresponding trace free tensors differ by the same constant factor. We use the sharper comparison of Sun and Wang \cite[Lemma~2.1]{SunWang}. For completeness, put $s=p-1$ and choose an orthonormal basis in which $L=\operatorname{diag}(d_1,\ldots,d_n)$, with $s\leq d_i\leq1$. Writing $H=W^\circ$, the symmetry of $H$ gives
\begin{align*}
 |H|^2&=\sum_iH_{ii}^2+2\sum_{i<j}H_{ij}^2,\\
 |V^\circ|^2&=\sum_iH_{ii}^2+\sum_{i<j}\left(\frac{d_i}{d_j}+\frac{d_j}{d_i}\right)H_{ij}^2.
\end{align*}
Since $s\leq d_i/d_j\leq s^{-1}$, we have
\[
 \frac{d_i}{d_j}+\frac{d_j}{d_i}\leq s+s^{-1},
 \qquad \frac{2s}{1+s^2}\leq1.
\]
Consequently,
\[
 |V^\circ|^2\leq\frac{1+s^2}{2s}|H|^2
 =\frac{1+(p-1)^2}{2(p-1)}Q(V),
\]
which proves \eqref{eq:Q-estimate}. The constant is attained by taking $H$ with only $H_{12}=H_{21}\ne0$ in an orthonormal eigenbasis with first vector $e$. When $p=2$, $L=I$ and $Q(V)=|V^\circ|^2$.
\end{proof}

We next obtain the boundary version of the weighted divergence identity. Its interior form, after a change of normalization, appears in Sun and Wang \cite[Lemma~2.4]{SunWang}; the weak formulation below makes the additional boundary contribution explicit and avoids requiring a classical boundary trace of $\nabla Z$.

\begin{proposition}\label{prop:integral-identity}
Let $u$ be a positive weak solution of \eqref{eq:intro-equation} with homogeneous Neumann boundary condition and assume the regularity established in Proposition~\ref{prop:stress-regularity}.  For every $\phi\in C_c^\infty(\overline M)$, we have
\begin{align}
 &\int_Mu^b\left[Q(V)+\Ric(Z,Z)\right]\phi\,dV_g
 +\int_{\partial M}u^b\II(Z,Z)\phi\,dA_g\notag\\
 &\qquad=-\int_Mu^b
 \left\langle V^\circ(Z),\nabla\phi\right\rangle dV_g.
 \label{eq:main-integral-identity}
\end{align}
\end{proposition}

\begin{proof}
For a smooth vector field $Z$, the Ricci commutation formula gives
\[
 \diver\left(\nabla_ZZ-\frac GnZ\right)
 =\tr(V^2)-\frac{G^2}{n}
 +\frac{n-1}{n}Z(G)+\Ric(Z,Z).
\]
The same identity holds distributionally for the present $Z$. Indeed, by Lemma~\ref{lem:weak-green},
\[
 F_Z=GZ-\nabla_ZZ
\]
has distributional divergence $G^2-\tr(V^2)-\Ric(Z,Z)$. Moreover, $GZ$ has divergence $Z(G)+G^2$. The latter product rule is valid because $G,Z\in W^{1,2}_{\mathrm{loc}}\cap L^\infty_{\mathrm{loc}}$. Subtracting the two identities yields the asserted formula.
The boundary flux is also understood weakly. Since
\[
 \nabla_ZZ-\frac GnZ=\frac{n-1}{n}GZ-F_Z
\]
and $GZ\in W^{1,2}_{\mathrm{loc}}$ is tangent to the boundary, Lemma~\ref{lem:weak-green} shows that the boundary contribution in the Green formula for $\nabla_ZZ-\frac GnZ$ is $-\II(Z,Z)$.

Since $u^b\phi$ is compactly supported and of class $C^1$, the weak Green formula extends to this weight by approximation. Multiplying the divergence identity by $u^b\phi$ and integrating by parts, we obtain
\begin{align}
 &\int_Mu^b\left[Q(V)+\Ric(Z,Z)\right]\phi\,dV_g
 +\int_{\partial M}u^b\II(Z,Z)\phi\,dA_g\notag\\
 &\qquad=-\int_Mu^b\left\langle\nabla_ZZ-\frac GnZ,\nabla\phi\right\rangle dV_g
 -\int_Mu^b\phi\,\mathcal T\,dV_g,
 \label{eq:identity-before-cancellation}
\end{align}
where
\begin{equation}\label{eq:T-definition}
 \mathcal T=
 \frac{n-1}{n}Z(G)
 +\frac bu\left[
 \langle\nabla u,\nabla_ZZ\rangle-\frac GnZ(u)
 \right].
\end{equation}
It remains to show that $\mathcal T=0$ almost everywhere.

Put $J=|\nabla u|^p=|S|^{p'}$, where $p'=p/(p-1)$. Since
$
 \nabla u=|S|^{p'-2}S,
$
the Sobolev chain rule gives
\begin{align}
 \langle\nabla u,\nabla_ZZ\rangle
 &=Z(u^{-a})\langle\nabla u,S\rangle
   +u^{-a}\langle\nabla u,\nabla_ZS\rangle\notag\\
 &=-au^{-a-1}JZ(u)+\frac1{p'}u^{-a}Z(J)\notag\\
 &=-au^{-b}JZ(u)+\frac{p-1}{p}u^{-a}Z(J).
 \label{eq:gradient-contraction}
\end{align}
On the other hand, \eqref{eq:G-formula} yields
\begin{align}
 Z(G)
 =-cu^{c-1}Z(u)
 +ab u^{-b-1}JZ(u)
 -au^{-b}Z(J).
 \label{eq:ZG-formula}
\end{align}
Substituting \eqref{eq:gradient-contraction} and \eqref{eq:ZG-formula} into \eqref{eq:T-definition}, the coefficient of $u^{-b}Z(J)$ is
\[
 -\frac{n-1}{n}a+\frac{p-1}{p}b=0
\]
by \eqref{eq:exponent-relations}. The coefficient of $u^{-b-1}JZ(u)$ is
\[
 ab\left(\frac{n-1}{n}-1+\frac1n\right)=0,
\]
and the coefficient of $u^{c-1}Z(u)$ is
\[
 -\frac{n-1}{n}c+\frac bn=0.
\]
Thus $\mathcal T=0$ almost everywhere. Finally,
\[
 \nabla_ZZ-\frac GnZ=V^\circ(Z),
\]
so \eqref{eq:identity-before-cancellation} becomes \eqref{eq:main-integral-identity}.
\end{proof}

\section{Proof of the main theorem}

We complete the proof of main theorem in this section. First, we prove that the finite energy condition eliminates the right hand side of \eqref{eq:main-integral-identity}. Choose Lipschitz cutoff functions $\eta_R$ such that
\[
 0\leq\eta_R\leq1,\qquad
 \eta_R=1\text{ on }B_R(o),\qquad
 \supp\eta_R\subset B_{2R}(o),
 \qquad |\nabla\eta_R|\leq\frac CR.
\]
The identity in Proposition~\ref{prop:integral-identity} extends to compactly supported Lipschitz test functions by approximation. Set $\phi=\eta_R^2$. Put $\kappa_p:=2(p-1)/(1+(p-1)^2)$. By Lemma~\ref{lem:algebra}, we have
\begin{align}
 &\kappa_p\int_Mu^b|V^\circ|^2\eta_R^2\,dV_g
 +\int_Mu^b\Ric(Z,Z)\eta_R^2\,dV_g\notag\\
 &\quad+\int_{\partial M}u^b\II(Z,Z)\eta_R^2\,dA_g
 \leq -2\int_Mu^b\eta_R
 \langle V^\circ(Z),\nabla\eta_R\rangle\,dV_g.
 \label{eq:cutoff-inequality}
\end{align}
According to Young's inequality, we have
\begin{align}
 &\frac{\kappa_p}{2}\int_Mu^b|V^\circ|^2\eta_R^2\,dV_g
 +\int_Mu^b\Ric(Z,Z)\eta_R^2\,dV_g\notag\\
 &\quad+\int_{\partial M}u^b\II(Z,Z)\eta_R^2\,dA_g
 \leq C(n,p)I_R,
 \label{eq:nonnegative-terms}
\end{align}
where
\begin{equation}\label{eq:tail-term}
 I_R:=\int_Mu^b|Z|^2|\nabla\eta_R|^2\,dV_g.
\end{equation}
Since
\[
 u^b|Z|^2=u^\gamma|\nabla u|^{2(p-1)},
 \qquad
 \gamma:=\frac{(2-p)n-p}{n-p},
\]
we have
\begin{equation}\label{eq:tail-expression}
 I_R\leq\frac C{R^2}\int_{A_R}u^\gamma|\nabla u|^{2(p-1)}\,dV_g,
 \qquad A_R:=B_{2R}(o)\setminus B_R(o).
\end{equation}
Set
\[
 E_R:=\int_{A_R}\bigl(|\nabla u|^p+u^{p^*}\bigr)\,dV_g.
\]
The finite energy assumption implies $E_R\to0$ as $R\to\infty$. By \eqref{eq:volume-growth},
\begin{equation}\label{eq:annulus-volume}
 \Vol(A_R)\leq CR^n.
\end{equation}

\begin{lemma}\label{lem:tail-vanishing}
For $1<p\leq2$ and $p<n$, one has $I_R\to0$ as $R\to\infty$.
\end{lemma}

\begin{proof}
We distinguish two cases according to the sign of $\gamma$.
Suppose first that $\gamma\geq0$, equivalently
$ 1<p\leq\frac{2n}{n+1}.
$
The exponents satisfy
\begin{equation}\label{eq:holder-exponents}
 \frac{\gamma}{p^*}+\frac{2(p-1)}p+\frac1n=1.
\end{equation}
At the endpoint $p=2n/(n+1)$, the factor $u^\gamma$ is $1$ and its Hölder exponent is omitted. Applying Hölder's inequality to \eqref{eq:tail-expression}, and then using \eqref{eq:annulus-volume}, we obtain
\begin{align*}
 I_R
 &\leq CR^{-2}
 \left(\int_{A_R}u^{p^*}\,dV_g\right)^{\gamma/p^*}
 \left(\int_{A_R}|\nabla u|^p\,dV_g\right)^{2(p-1)/p}
 \Vol(A_R)^{1/n}\\
 &\leq CR^{-1}E_R^{\frac{n-1}{n}}\longrightarrow0.
\end{align*}

Suppose next that $\gamma<0$, equivalently,
$
 \frac{2n}{n+1}<p\leq2.
$
By Lemma~\ref{lem:lower-bound}, for all sufficiently large $R$ and all $x\in A_R$, we obtain 
\[
 u(x)\geq CR^{-\frac{n-p}{p-1}}.
\]
Since $\gamma<0$, this implies that
\[
 u^\gamma\leq CR^{-\frac{n-p}{p-1}\gamma}
 \quad\text{on }A_R.
\]
At $p=2$ the volume factor in the following estimate is omitted, since $2(p-1)=p$. Consequently, by H\"older's inequality and \eqref{eq:annulus-volume}, we have
\begin{align*}
 I_R
 &\leq CR^{-2-\frac{n-p}{p-1}\gamma}
 \int_{A_R}|\nabla u|^{2(p-1)}\,dV_g\\
 &\leq CR^{-2-\frac{n-p}{p-1}\gamma}
 \left(\int_{A_R}|\nabla u|^p\,dV_g\right)^{\frac{2(p-1)}p}
 \Vol(A_R)^{\frac{2-p}{p}}\\
 &\leq CR^{-\delta}E_R^{\frac{2(p-1)}p},
\end{align*}
where a direct simplification gives
\[
 \delta=\frac{(n-p)(2-p)}{p(p-1)}\geq0.
\]
When $p=2$, we have $\gamma=-2/(n-2)$, $u^\gamma\leq CR^2$ on $A_R$, and $\delta=0$ and the estimate reduces to $I_R\leq C\int_{A_R}|\nabla u|^2\,dV_g$. Since $E_R\to0$, it follows that $I_R\to0$ throughout this range.
\end{proof}

We can now obtain the equality case in the integral inequality.

\begin{proposition}\label{prop:analytic-rigidity}
Under the assumptions of Theorem~\ref{thm:main},
\begin{equation}\label{eq:analytic-equality}
 V^\circ=0,\qquad \Ric(Z,Z)=0
 \quad\text{almost everywhere on }M.
\end{equation}
Moreover, $\II(Z,Z)=0$ almost everywhere on $\partial M$.
\end{proposition}

\begin{proof}
Fix a compact set $K\subset\overline M$. For all sufficiently large $R$, $\eta_R=1$ on $K$. Letting $R\to\infty$ in \eqref{eq:nonnegative-terms} and using Lemma~\ref{lem:tail-vanishing}, we obtain
\[
 \int_Ku^b|V^\circ|^2\,dV_g=0,
 \qquad
 \int_Ku^b\Ric(Z,Z)\,dV_g=0.
\]
Since $u>0$, the first two conclusions in \eqref{eq:analytic-equality} follow. The boundary conclusion follows in the same way from the boundary integral in \eqref{eq:nonnegative-terms}.
\end{proof}

The remaining argument is geometric. We give the rigidity statement for the vector field obtained above.

\begin{lemma}\label{lem:homothetic-boundary}
Let $(M^n,g)$ be a connected complete Riemannian manifold with nonempty smooth boundary. Suppose that there exists a smooth vector field $Y$ such that
\begin{equation}\label{eq:Y-equation}
 \nabla_XY=X\quad\text{for every }X\in TM,
 \qquad Y\in T\partial M.
\end{equation}
Then $(M,g)$ is isometric to the Euclidean closed half space $\overline{\R^n_+}$.
\end{lemma}

\begin{proof}
Let $\Phi_t$ be the flow of $-Y$. Along this flow,
\[
 \frac{d}{dt}|Y(\Phi_t(x))|^2
 =-2g(\nabla_YY,Y)(\Phi_t(x))
 =-2|Y(\Phi_t(x))|^2.
\]
Thus
\begin{equation}\label{eq:Y-flow-norm}
 |Y(\Phi_t(x))|=e^{-t}|Y(x)|.
\end{equation}
The length of the part of the flow line after time $t$ is at most $e^{-t}|Y(x)|$. Completeness therefore implies that $\Phi_t(x)$ exists for all $t\geq0$ and converges to a point $q_x\in M$. The same differential equation shows that the speed is bounded on every finite time interval, including intervals with negative time, so the flow is complete in both directions. Moreover,
\[
 \mathcal L_Yg=2g,
 \qquad \Phi_t^*g=e^{-2t}g.
\]
Consequently,
\begin{equation}\label{eq:flow-distance}
 d_g(\Phi_t(x),\Phi_t(y))=e^{-t}d_g(x,y).
\end{equation}
Letting $t\to\infty$ in \eqref{eq:flow-distance} shows that $q_x=q_y$ for all $x,y\in M$. We denote this common limit by $q$. Since $Y$ is tangent to the boundary, the flow preserves $\partial M$. Starting from a boundary point shows that $q\in\partial M$ and we also have $Y(q)=0$.

We next show that $M$ is flat and that its boundary is totally geodesic. The homothety relation $\Phi_t^*g=e^{-2t}g$ implies
\[
 |\Rm|_g(\Phi_t(x))=e^{2t}|\Rm|_g(x).
\]
For fixed $x$, the left hand side remains bounded as $\Phi_t(x)\to q$, because the metric is smooth near $q$. Letting $t\to\infty$ gives $\Rm(x)=0$. Hence $\Rm\equiv0$ on $M$. We also show that the boundary is totally geodesic. For $x\in\partial M$, the flow $\Phi_t$ restricts to a homothety of the induced boundary metric with length ratio $e^{-t}$. Equivalently, $\Phi_t^*g=e^{-2t}g$. Under multiplication of the ambient metric by a positive constant $c$, the norm of the second fundamental form is multiplied by $c^{-1/2}$. Naturality under pullback therefore gives
\begin{equation}\label{eq:II-flow-scaling}
 |\II|_g(\Phi_t(x))=e^t|\II|_g(x),\qquad x\in\partial M.
\end{equation}
As $t\to\infty$, the point $\Phi_t(x)$ converges to the smooth boundary point $q$, where $|\II|_g$ is bounded. The identity \eqref{eq:II-flow-scaling} forces $\II(x)=0$. Since $x$ was arbitrary, $\II\equiv0$ on $\partial M$.

There is therefore a neighbourhood $U$ of $q$ and a local isometry
\[
 \Psi:U\longrightarrow B_\rho^+
\]
onto a Euclidean half ball, taking $q$ to the origin and $U\cap\partial M$ to the flat part of its boundary. In these coordinates, \eqref{eq:Y-equation} and $Y(q)=0$ imply
\[
 \Psi_*Y(x)=x.
\]
The local flow of $-Y$ is consequently multiplication by $e^{-t}$ in these coordinates.

For any $x\in M$, choose $t$ sufficiently large that $\Phi_t(x)\in U$, and define
\begin{equation}\label{eq:global-isometry}
 F(x):=e^t\Psi(\Phi_t(x)).
\end{equation}
The local flow relation shows that this definition is independent of the sufficiently large choice of $t$. Since $\Phi_t^*g=e^{-2t}g$, the map $F$ is a local isometry. It is injective because the flow maps are injective. It is surjective because, for every $z\in\overline{\R^n_+}$, one can choose $t$ so large that $e^{-t}z\in B_\rho^+$ and then use the inverse flow for the finite time $t$. Finally, $F$ maps the boundary onto the boundary. Thus $F$ is a global isometry from $M$ onto $\overline{\R^n_+}$.
\end{proof}

\begin{proof}[Proof of Theorem~\ref{thm:main}]
By Proposition~\ref{prop:analytic-rigidity},
\[
 \nabla_XZ=hX,
 \qquad h:=\frac Gn,
\]
in the weak sense. By Lemma~\ref{lem:critical-divergence}, $h=G/n\in W^{1,2}_{\mathrm{loc}}$. In local coordinates the equation is
\[
 \partial_iZ^j=h\delta_i^j-\Gamma_{ik}^jZ^k.
\]
The right hand side belongs to $W^{1,2}_{\mathrm{loc}}$, since the Christoffel symbols are smooth and $Z\in W^{1,2}_{\mathrm{loc}}$. Hence $Z\in W^{2,2}_{\mathrm{loc}}$, and covariant second derivatives commute in the distributional sense. Applying the Ricci commutation formula to $\nabla_iZ^j=h\delta_i^j$ and contracting yields
\begin{equation}\label{eq:ricci-h}
 (n-1)\nabla h=-\Ric(Z,\cdot)
\end{equation}
as an identity of $L^2_{\mathrm{loc}}$ one forms. The sign follows from the curvature convention in \eqref{eq:vector-divergence}.
Since $\Ric\geq0$ and $\Ric(Z,Z)=0$, the Cauchy--Schwarz inequality for the nonnegative quadratic form $\Ric$ implies
\[
 \Ric(Z,\cdot)=0.
\]
It follows from \eqref{eq:ricci-h} that $\nabla h=0$. Since $M$ is connected, $h$ is a constant, say $h=\lambda$.

By \eqref{eq:G-formula},
\[
 n\lambda=-u^c-au^{-b}|\nabla u|^p<0.
\]
Hence $\lambda<0$. Define
\[
 Y:=\frac Z\lambda.
\]
Then
\[
 \nabla_XY=X,
 \qquad Y\in T\partial M.
\]
The vector field is initially obtained in the Sobolev sense. Since $Z$ is continuous and satisfies a first order system with smooth coefficients and constant right hand side, the equation implies that $Y$ is $C^1$, and then smooth by bootstrapping. Lemma~\ref{lem:homothetic-boundary} applies and gives
\[
 (M,g)\cong\overline{\R^n_+}.
\]

It remains to determine $u$. In the Euclidean coordinates provided by the isometry, let $x_0$ be the point corresponding to the zero $q$ of $Y$. Since $\nabla Z=\lambda I$ and $Z(q)=0$,
\begin{equation}\label{eq:Z-linear}
 Z(x)=\lambda(x-x_0),\qquad x_0\in\partial\R^n_+.
\end{equation}
Set
$
 w=u^{-\frac p{n-p}}.
$
A direct differentiation gives
\begin{equation}\label{eq:Z-w}
 Z=-\left(\frac{n-p}{p}\right)^{p-1}
 |\nabla w|^{p-2}\nabla w.
\end{equation}
Combining \eqref{eq:Z-linear} and \eqref{eq:Z-w}, we obtain
$
 |\nabla w|^{p-2}\nabla w=C(x-x_0)
$
for some constant $C>0$. Inverting the map $\xi\mapsto|\xi|^{p-2}\xi$ yields
\[
 \nabla w=C^{\frac1{p-1}}|x-x_0|^{\frac{2-p}{p-1}}(x-x_0).
\]
Integration gives
\[
 w=A+B|x-x_0|^{\frac p{p-1}}
\]
for constants $A,B>0$. Consequently,
\[
 u(x)=\left(A+B|x-x_0|^{\frac p{p-1}}\right)^{-\frac{n-p}{p}}.
\]
Substitution into \eqref{eq:intro-equation} gives
\[
 nAB^{p-1}=\left(\frac{p-1}{n-p}\right)^{p-1}.
\]
This proves the theorem. For completeness, if $r=|x-x_0|$ and $m=p/(p-1)$, direct differentiation gives
\[
 -\Delta_p\bigl(A+Br^m\bigr)^{-\frac{n-p}{p}}
 =nA\left(\frac{n-p}{p-1}B\right)^{p-1}
 \bigl(A+Br^m\bigr)^{-\frac{np-n+p}{p}}.
\]
Since $p^*-1=(np-n+p)/(n-p)$, the relation \eqref{eq:constant-relation} is exactly the condition that the right hand side equals $u^{p^*-1}$. The normal derivative vanishes on the boundary because $x_0\in\partial\mathbb R^n_+$, and the decay at infinity gives finite energy.
\end{proof}

\begin{remark}
The conclusion of Theorem~\ref{thm:main} is consistent with the classification in convex cones obtained by Ciraolo, Figalli and Roncoroni \cite{CFR}. In particular, when the ambient manifold is already the Euclidean half space, their theorem gives the same family of solutions. 
\end{remark}






\noindent\textbf{Disclosure on AI assistance.}
During the preparation of this work, the author used ChatGPT 6 to assist in verifying calculations and optimizing proofs. The author has reviewed the content and takes full responsibility for it.


\begin{thebibliography}{99}

\bibitem{ACP}
C. A. Antonini, G. Ciraolo and F. Pagliarin,
\emph{Second-order regularity for degenerate $p$-Laplace type equations with log-concave weights},
J. Lond. Math. Soc. (2) \textbf{112} (2025), no. 3, Article e70299.

\bibitem{Aubin}
T. Aubin,
\emph{Probl\`emes isop\'erim\'etriques et espaces de Sobolev},
J. Differential Geometry \textbf{11} (1976), no. 4, 573--598.

\bibitem{CGS}
L. A. Caffarelli, B. Gidas and J. Spruck,
\emph{Asymptotic symmetry and local behavior of semilinear elliptic equations with critical Sobolev growth},
Comm. Pure Appl. Math. \textbf{42} (1989), no. 3, 271--297.

\bibitem{CMR}
G. Catino, D. D. Monticelli and A. Roncoroni,
\emph{On the critical $p$-Laplace equation},
Adv. Math. \textbf{433} (2023), Article 109331.

\bibitem{CianchiMazya}
A. Cianchi and V. G. Maz'ya,
\emph{Second order two-sided estimates in nonlinear elliptic problems},
Arch. Ration. Mech. Anal. \textbf{229} (2018), no. 2, 569--599.

\bibitem{CCR}
G. Ciraolo, R. Corso and A. Roncoroni,
\emph{Classification and non-existence results for weak solutions to quasilinear elliptic equations with Neumann or Robin boundary conditions},
J. Funct. Anal. \textbf{280} (2021), no. 1, Article 108787.

\bibitem{CFR}
G. Ciraolo, A. Figalli and A. Roncoroni,
\emph{Symmetry results for critical anisotropic $p$-Laplacian equations in convex cones},
Geom. Funct. Anal. \textbf{30} (2020), no. 3, 770--803.

\bibitem{CiraoloGattiClass}
G. Ciraolo and M. Gatti,
\emph{Classification results for bounded positive solutions to the critical $p$-Laplace equation},
Nonlinear Anal. \textbf{272} (2026), Article 114190.

\bibitem{CiraoloGattiStab}
G. Ciraolo and M. Gatti,
\emph{On the stability of the critical $p$-Laplace equation},
J. Funct. Anal. \textbf{291} (2026), no. 7, Article 111575.

\bibitem{DMMS}
L. Damascelli, S. Merch\'an, L. Montoro and B. Sciunzi,
\emph{Radial symmetry and applications for a problem involving the $-\Delta_p(\cdot)$ operator and critical nonlinearity in $\mathbb R^n$},
Adv. Math. \textbf{265} (2014), 313--335.

\bibitem{Gigli}
N. Gigli,
\emph{On the differential structure of metric measure spaces and applications},
Mem. Amer. Math. Soc. \textbf{236} (2015), no. 1113.

\bibitem{GigliMondinoSemola}
N. Gigli, A. Mondino and D. Semola,
\emph{On the notion of Laplacian bounds on RCD spaces and applications},
Proc. Amer. Math. Soc. \textbf{152} (2024), no. 2, 829--841.

\bibitem{GigliViolo}
N. Gigli and I. Y. Violo,
\emph{Monotonicity formulas for harmonic functions in $\mathrm{RCD}(0,N)$ spaces},
J. Geom. Anal. \textbf{33} (2023), Article 100.

\bibitem{GT}
D. Gilbarg and N. S. Trudinger,
\emph{Elliptic Partial Differential Equations of Second Order},
Classics in Mathematics, Springer, Berlin, 2001.

\bibitem{HondaSun}
S. Honda and S. Sun,
\emph{From almost smooth spaces to RCD spaces},
Calc. Var. Partial Differential Equations \textbf{65} (2026), Article 131.


\bibitem{LiebermanOblique}
G. M. Lieberman,
\emph{The nonlinear oblique derivative problem for quasilinear elliptic equations},
Nonlinear Anal. \textbf{8} (1984), no. 1, 49--65.

\bibitem{Lieberman}
G. M. Lieberman,
\emph{Boundary regularity for solutions of degenerate elliptic equations},
Nonlinear Anal. \textbf{12} (1988), 1203--1219.

\bibitem{LiebermanHigher}
G. M. Lieberman,
\emph{Higher regularity for nonlinear oblique derivative problems in Lipschitz domains},
Ann. Scuola Norm. Sup. Pisa Cl. Sci. (5) \textbf{1} (2002), no. 1, 111--151.

\bibitem{MadeiraMiyagakiNobrega}
G. F. Madeira, O. H. Miyagaki and A. B. N\'obrega,
\emph{A critical Neumann problem with anisotropic $p$-Laplacian},
Calc. Var. Partial Differential Equations \textbf{65} (2026), Article 96.

\bibitem{MMS}
L. Montoro, L. Muglia and B. Sciunzi,
\emph{Optimal second order boundary regularity for solutions to $p$-Laplace equations},
Calc. Var. Partial Differential Equations \textbf{64} (2025), Article 50.

\bibitem{Ou}
Q. Ou,
\emph{On the classification of entire solutions to the critical $p$-Laplace equation},
Math. Ann. \textbf{392} (2025), 1711--1729.

\bibitem{Sciunzi}
B. Sciunzi,
\emph{Classification of positive $\mathcal D^{1,p}(\mathbb R^N)$ solutions to the critical $p$-Laplace equation in $\mathbb R^N$},
Adv. Math. \textbf{291} (2016), 12--23.

\bibitem{SunWang}
L. Sun and Y. Wang,
\emph{Critical quasilinear equations on Riemannian manifolds},
arXiv:2502.08495, 2025.

\bibitem{Talenti}
G. Talenti,
\emph{Best constant in Sobolev inequality},
Ann. Mat. Pura Appl. (4) \textbf{110} (1976), 353--372.

\bibitem{Vetois}
J. V\'etois,
\emph{A priori estimates and application to the symmetry of solutions for critical $p$-Laplace equations},
J. Differential Equations \textbf{260} (2016), 149--161.

\bibitem{Vetois2024}
J. V\'etois,
\emph{A note on the classification of positive solutions to the critical $p$-Laplace equation in $\mathbb R^n$},
Adv. Nonlinear Stud. \textbf{24} (2024), no. 3, 543--552.

\bibitem{YuZhou}
B. Yu and Y. Zhou,
\emph{A Liouville type theorem for $m$-Laplacian equations with conormal boundary condition in the half space},
Adv. Nonlinear Stud. (2026), published online 20 November 2026,
\href{https://doi.org/10.1515/ans-2023-0249}{doi:10.1515/ans-2023-0249}.

\end{thebibliography}
\end{document}